\documentclass[11pt]{amsart}
\usepackage[margin=1.13in]{geometry}
\usepackage{amsmath,amssymb,amsthm,mathtools}
\usepackage{mathrsfs} 
\usepackage[colorlinks=true,linkcolor=blue,citecolor=blue,urlcolor=blue]{hyperref}
\allowdisplaybreaks
\numberwithin{equation}{section}
\newtheorem{theorem}{Theorem}[section]
\newtheorem{maintheorem}{Theorem}

\newtheorem{lemma}[theorem]{Lemma}
\theoremstyle{remark}
\newtheorem{remark}[theorem]{Remark}
\newcommand{\R}{\mathbb R}
\newcommand{\C}{\mathbb C}
\newcommand{\N}{\mathbb N}
\newcommand{\Pp}{\mathscr P}
\newcommand{\K}{\mathscr K}
\newcommand{\E}{\mathscr E}
\newcommand{\FL}{\mathscr L} 
\newcommand{\ip}[2]{\langle #1,#2\rangle}
\newcommand{\dd}{\mathrm d}

\newcommand{\TV}{\mathrm{TV}}
\newcommand{\op}{\mathrm{op}}
\DeclareMathOperator{\supp}{supp}
\DeclareMathOperator{\conv}{conv}
\DeclareMathOperator{\diag}{diag}
\DeclareMathOperator{\Ree}{\mathscr{R}\mkern-3mu\mathit{e}}

\title{Analytic Disintegration of the Dunkl Kernel}
\author{El Hassan Youssfi}
\address{Aix-Marseille Universit\'e, Institut de Math\'ematiques de Marseille (I2M), UMR 7373, Site de Saint Charles, 3 place Victor Hugo, Case 19, 13331 Marseille C\'edex 3, France}
\email{el-hassan.youssfi@univ-amu.fr}
\hypersetup{pdfauthor={El Hassan Youssfi},pdftitle={Analytic Disintegration of the Dunkl Kernel}}
\subjclass[2020]{Primary 33C52; Secondary 32A10, 32A20, 46F12.}
\keywords{Dunkl kernel, Dunkl intertwining operator, complex multiplicities, integral representation, analytic continuation, absolute continuity, total variation, Fourier--Stieltjes algebra, bounded variation.}
\date{}
\begin{document}
\begin{abstract}
We develop a Fourier--Stieltjes approach to the analytic disintegration of the Dunkl kernel and prove the de Jeu--R\"osler conjecture for complex multiplicities whose nonzero values have strictly positive real parts. At every base point, the representing measure is absolutely continuous with respect to relative Lebesgue measure on the convex hull of the orbit generated by the reflections associated with nonzero multiplicities. For nonnegative real multiplicities, we independently establish the stronger equivalence recently announced by Jiang, Jing, Liu and Wang. For each fixed base point, this equivalence extends to the total variation measures for almost every complex multiplicity on each domain with fixed multiplicity support. We extend de Jeu's distributional representation to all regular complex multiplicities. For each fixed base point, the representing distribution depends holomorphically on the multiplicity throughout the regular locus in the strong topology of $\E'(\R^d)$ and extends meromorphically to the full multiplicity space. Equivalent Fourier and moment criteria for finite measure representation yield exact formulas for the total variation norm and new proofs of R\"osler's positivity and integral representation theorems. On domains with fixed multiplicity support, the representing measures and their densities depend holomorphically on the multiplicity in total variation and $L^1$, respectively. Finally, for root systems with a single reflection class, a regular multiplicity admits a finite measure representation off the reflecting hyperplanes if and only if its common value is zero or has strictly positive real part.
\end{abstract}
\maketitle

\section{Introduction}\label{sec:intro}

The absolute continuity of the measures representing the Dunkl kernel was an open problem for more than two decades. For nonnegative real multiplicities, R\"osler \cite{Roesler99} established their existence as probability measures supported in the convex hull of a reflection orbit. In 2002, R\"osler and de Jeu \cite[Introduction and Remark~5]{RoeslerDeJeuAsymptotic} conjectured absolute continuity at points off the reflecting hyperplanes when the roots with positive multiplicity span the ambient space. A proof was claimed by Trimèche \cite{Trimeche10}. In July 2026, Langen \cite[Theorem~7.2 and Remark~2.6]{Langen26} obtained an $L^2$ density for spanning root systems, regular base points and real multiplicities $k>1/2$. In August 2026, Brennecken and R\"osler \cite{BrenneckenRoesler26} identified essential flaws in Trimèche's proof and restated it as Conjecture~A. More recently, Jiang, Jing, Liu and Wang \cite[Theorem~1.1]{JiangJingLiuWang} announced its resolution and, more generally, equivalence to relative Lebesgue measure on the convex hull of the orbit generated by the reflections with positive multiplicity, for every real $k\ge0$.

Our aim is to study the distributional and measure-theoretic representations of the kernel for complex multiplicities. We give new proofs of R\"osler's positivity and integral representation theorems and of the de Jeu--R\"osler conjecture, including the stronger equivalence announced in \cite{JiangJingLiuWang}. Moreover, the Fourier--Stieltjes estimates underlying our approach extend beyond the real case, without requiring positivity of the representing measures.

First, Theorem~\ref{thm:distribution} extends de Jeu's distributional representation \cite[Corollary~3.3]{deJeu93} from multiplicities with nonnegative real parts to the entire regular parameter set, preserving convex support and establishing strong distribution-valued holomorphy. Next, applying Maserick's theory \cite{Maserick1975,Maserick1977,Maserick1985}, Theorem~\ref{thm:criterion} gives equivalent Fourier and moment criteria for measure representation, both yielding the total variation norm. The passage to continuous semicharacters is also part of the Bochner--Weil framework developed in \cite{Youssfi1994,Youssfi1998}.

Theorem~\ref{thm:measure} extends R\"osler's integral representation to complex multiplicities whose nonzero values have strictly positive real parts. The representing measures have mass one and are supported in the convex hull of the orbit under the corresponding reflections. When the set of roots of nonzero multiplicity is fixed, their total variation norms are locally bounded, uniformly in the base point, and $k\mapsto\mu_x^k$ is holomorphic in total variation. This strengthens the weak analyticity furnished, for strictly positive real parts, by \cite[Lemma~2.7]{RoeslerVoitSonine}: for fixed $\Ree k\ge0$, R\"osler and Voit prove analyticity of $k'\mapsto(V_{k'}V_k^{-1}\varphi)(x)$ for $\Ree k'>0$ and Schwartz functions $\varphi$. Taking $k=0$ gives weak distributional analyticity.

The proof combines the classical radial equations \cite{deJeu93,RoeslerDeJeuAsymptotic}, whose algebraic counterparts occur in \cite{MaslouhiYoussfi,MaslouhiYoussfiCorr,DeleavalDemniYoussfi}, with matrix product approximations and oscillatory block decoupling in the Fourier--Stieltjes algebra. The resulting uniform variation estimates establish measure representation; the regularizing part of the matrix decomposition yields absolute continuity. For real $k\ge0$, the products preserve positivity and mass, giving R\"osler's probability representation without invoking his positivity theorem.

In Theorem~\ref{thm:absolute-continuity}, we prove absolute continuity for every complex multiplicity in the domain of Theorem~\ref{thm:measure}, including points on reflecting hyperplanes, relative to Lebesgue measure on the affine hull of the corresponding orbit. Moreover, the densities are $L^1$-holomorphic, with bounds uniform in the base point on compact parameter sets with fixed multiplicity support. In the real case, reverse absolute continuity follows from the reflection-chain realization and a simplex argument related to \cite[Proposition~3.1]{JiangJingLiuWang}. Thus Theorems~\ref{thm:measure} and \ref{thm:absolute-continuity} establish all assertions of \cite[Theorem~1.1]{JiangJingLiuWang} without invoking that theorem. Beyond the real case, $L^1$-holomorphy gives equivalence of the total variations to relative Lebesgue measure for almost every complex multiplicity, for each fixed base point and fixed set of roots of nonzero multiplicity. We do not address the separate problem of the dual intertwining measures in \cite[Theorem~1.4]{JiangJingLiuWang}.

For real $k\ge0$, there is also a connection with randomly switched differential equations. Let $J_t$ be the continuous-time chain on the subgroup $G(k)$ generated by the reflections of nonzero multiplicity, with transitions $g\mapsto s_ag$ at rate $k(a)$, $a\in R_+$. Lemma~\ref{lem:finite-time} gives finite-time approximations to the law of
\[
 \int_0^\infty e^{-s}J_s x\,\dd s,
 \qquad J_0=e,
\]
which represents $E_k(x,\cdot)$. For a two-sided stationary chain, the system
\[
 \dot Y_t=J_t x-Y_t,
 \qquad Y_t=\int_{-\infty}^t e^{-(t-s)}J_sx\,\dd s
\]
has the indicated stationary solution. By reversibility (the generator is symmetric), the law of $Y_0$ conditional on $J_0=e$ is the representing measure. The spatial marginal averages these conditional laws, and the differences of the vector fields $y\mapsto gx-y$ span the direction space of $\operatorname{conv}(G(k)x)$; see \cite{BakhtinHurth12,BenaimLeBorgneMalrieuZitt15} for invariant densities of randomly switched systems. In contrast, our Fourier--Stieltjes estimates also apply when complex multiplicities no longer define a Markov process.

Finally, using the scalar continuation \cite{Opdam93} and its singular set \cite{DJO}, Theorem~\ref{thm:meromorphic} establishes distribution-valued meromorphic continuation preserving convex support. Theorem~\ref{thm:sharpness} gives necessary conditions for measure representation, including directions on reflecting hyperplanes, and an exact characterization for systems with one reflection class at points off the reflecting hyperplanes.

Let $R\subset\R^d$ be a reduced root system, $R_+$ a positive subsystem, $G$ its finite reflection group and $s_a$ the reflection in the hyperplane orthogonal to $a$. Write $\N_0=\{0,1,2,\ldots\}$. The multiplicity space is
\[
\K=\{k:R\longrightarrow\C:\ k(ga)=k(a)\text{ for all }g\in G,\ a\in R\}.
\]
Write $\Ree k\ge0$ if all real parts are nonnegative. Let $b=\dim_{\C}\K$. Assigning one coordinate to each reflection class identifies $\K$ with $\C^b$, with its Lebesgue measure. Define
\[
 \K_+=\{k\in\K:\Ree k(a)>0\text{ for every }a\in R\}.
\]
We also consider the larger set
\[
 \K_* =\{k\in\K:\ k(a)=0\text{ or }\Ree k(a)>0
                     \text{ for every }a\in R\}.
\]
For a multiplicity $k$, define the set of roots of nonzero multiplicity and its reflection subgroup by
\[
 R(k)=\{a\in R:k(a)\ne0\},\qquad
 G(k)=\langle s_a:a\in R(k)\rangle.
\]
If $R(k)=\varnothing$, we set $G(k)=\{e\}$. Thus $\K_+\subseteq\K_*\subseteq\{k:\Ree k\ge0\}$, and $\K_*$ contains every nonnegative real multiplicity.
Index the $b$ reflection classes by $1,\ldots,b$, and write $k_j$ for the common value on class $j$. For $I\subseteq\{1,\ldots,b\}$, let $R_I$ be the union of the root classes indexed by $I$, and set
\[
 \K_I=\{k\in\K:k_j=0\ (j\notin I),\ \Ree k_j>0\ (j\in I)\},
 \qquad G_I=\langle s_a:a\in R_I\rangle.
\]
Then $\K_*=\bigsqcup_I\K_I$, with $R(k)=R_I$ and $G(k)=G_I$ on $\K_I$. Each $\K_I$ is open in the coordinate subspace $\{k:k_j=0\ (j\notin I)\}\simeq\C^{|I|}$. Holomorphy and almost-everywhere assertions on $\K_I$ are understood in the coordinates indexed by $I$. For $I=\varnothing$, this set is $\{0\}$, with zero-dimensional Lebesgue measure interpreted as unit mass.
The Dunkl operators are normalized by
\begin{equation}\label{eq:dunkl}
 T_v(k)f(x)=\partial_v f(x)+\sum_{a\in R_+} k(a)\ip{a}{v}
 \frac{f(x)-f(s_ax)}{\ip{a}{x}}.
\end{equation}
Inner products are extended complex bilinearly. For a nonreduced system, one can retain a unit root on each positive ray and sum the multiplicities on that ray: the contributions of proportional roots in \eqref{eq:dunkl} differ only by their multiplicity factors. This preserves the operators and their representing measures. Let $\Pp=\C[x_1,\ldots,x_d]$ and $\Pp_n$ be its subspace of homogeneous polynomials of degree $n$. The Dunkl operators commute and lower degree by one \cite[Theorem~2.1 and Lemma~2.2]{RoeslerNotes}:
\[
 T_v(k)T_w(k)=T_w(k)T_v(k),\qquad
 T_v(k)\Pp_n\subseteq\Pp_{n-1}\quad(n\ge1).
\]
The singular and regular multiplicities are described by
\[
 \K^{\mathrm{sing}}=\{k\in\K:\exists p\in\Pp\setminus\C,
 \ T_v(k)p=0\text{ for every }v\in\R^d\},\qquad
 \K^{\mathrm{reg}}=\K\setminus\K^{\mathrm{sing}}.
\]
The singular set $\K^{\mathrm{sing}}$ is a locally finite union of affine hyperplanes and hence is closed; its complement $\K^{\mathrm{reg}}$ is open and contains $\{k:\Ree k\ge0\}$ \cite{DJO,Opdam93} (see also \cite[Corollary~2.21]{DunklOpdam03}). Regularity is equivalent to the existence of the unique linear isomorphism $V_k$ of $\Pp$ preserving each homogeneous subspace $\Pp_n$ and satisfying
\begin{equation}\label{eq:intertwine}
 V_k1=1,\qquad T_v(k)V_k=V_k\partial_v.
\end{equation}
For $k\in\K^{\mathrm{reg}}$, the Dunkl kernel is
\begin{equation}\label{eq:kernel}
 E_k(x,z)=\sum_{n=0}^{\infty}E_{k,n}(x,z),\qquad
 E_{k,n}(x,z)=\frac1{n!}V_k[\ip{\cdot}{z}^{n}](x).
\end{equation}
It is symmetric and satisfies
\begin{equation}\label{eq:eigen}
 T_v^x(k)E_k(x,z)=\ip{v}{z}E_k(x,z),\qquad E_k(0,z)=1.
\end{equation}
By \cite[Proposition~6.7]{Opdam93}, the scalar kernel has a jointly meromorphic continuation in the multiplicity. The polar-set description \cite[Section~9, in particular Theorem~9.7]{Opdam93} and the singular-multiplicity classification \cite{DJO} give joint holomorphy on $\K^{\mathrm{reg}}\times\C^d\times\C^d$.

Denote the convex and affine hulls of the orbit by
\[
 K_x=\conv(Gx),\qquad \mathscr A_x=\operatorname{aff}(Gx),\qquad x\in\R^d.
\]
For $k\in\K_I$ the orbit $G_Ix$ has convex and affine hulls
\[
 K_{x,I}=\conv(G_Ix)=K_x(k),\qquad \mathscr A_{x,I}=\operatorname{aff}(G_Ix).
\]
For any affine space $\mathscr A$, denote by $\lambda_{\mathscr A}$ its relative Lebesgue measure, with unit mass if $\mathscr A$ is a singleton. Write
\[
 \lambda_x=\lambda_{\mathscr A_x}|_{K_x},\qquad
 \lambda_{x,I}=\lambda_{\mathscr A_{x,I}}|_{K_{x,I}}.
\]
For $I=\{1,\ldots,b\}$ these notations agree with those for the full group. For a compact set $K$, let $\mathscr M(K)=C(K)^*$ denote the finite complex Borel measures supported in $K$, with total variation norm $\|\cdot\|_{\mathrm{TV}}$.

Let $\E'(\R^d)$ be the strong dual of $C^\infty(\R^d)$, the space of compactly supported distributions. Our Fourier--Laplace convention is
\[
 \FL u(z)=\ip{u}{e^{\ip{\cdot}{z}}},\qquad
 \widehat u(\xi)=\FL u(-i\xi).
\]
For integrable functions, the corresponding convention is $\widehat f(\xi)=\int_{\R^d}f(y)e^{-i\ip{y}{\xi}}\,\dd y$. Pairings with functions not compactly supported are defined by inserting a smooth cutoff equal to one on a neighborhood of the support.

\section{Statement of the main results}\label{sec:main}

\begin{maintheorem}[Distributional representation]\label{thm:distribution}
For every $k\in\K^{\mathrm{reg}}$ and every $x\in\R^d$, there is a unique compactly supported distribution $u_x^k\in\E'(\R^d)$ such that
\begin{equation}\label{eq:distrep}
 \supp u_x^k\subset K_x,\qquad
 E_k(x,z)=\ip{u_x^k}{e^{\ip{\cdot}{z}}},\qquad
 V_kp(x)=\ip{u_x^k}{p}\quad(p\in\Pp).
\end{equation}
The map $k\mapsto u_x^k$ is holomorphic on $\K^{\mathrm{reg}}$ in the strong distribution topology.
\end{maintheorem}

\begin{maintheorem}[Criteria for measure representation]\label{thm:criterion}
For each $k\in\K^{\mathrm{reg}}$ and $x\in\R^d$, the necessary and sufficient condition for $u_x^k$ to be a finite complex measure is
\begin{equation}\label{eq:measure-criterion}
 \|E_k(x,i\,\cdot)\|_{\mathrm{BV}_\tau}<\infty,
\end{equation}
where $\|\cdot\|_{\mathrm{BV}_\tau}$ denotes Maserick's variation defined in \eqref{eq:BV} (BV stands for bounded variation). In that case $\|u_x^k\|_{\TV}=\|E_k(x,i\,\cdot)\|_{\mathrm{BV}_\tau}$. Equivalently, if $\{b_{\nu,m}\}_{\nu\in\{0,\ldots,m\}^d}$ is the tensor-product Bernstein basis of degree $m$ in each variable on a cube containing $K_x$, the corresponding moment criterion is
\begin{equation}\label{eq:bernstein-criterion}
 \sup_{m\ge1}\sum_{\nu\in\{0,\ldots,m\}^d}|V_k b_{\nu,m}(x)|<\infty.
\end{equation}
The supremum also equals $\|u_x^k\|_{\TV}$ when finite.
\end{maintheorem}

\begin{maintheorem}[Complex extension of R\"osler's representation]\label{thm:measure}
Both criteria \eqref{eq:measure-criterion} and \eqref{eq:bernstein-criterion} hold for every $k\in\K_*$ and every $x\in\R^d$. Consequently, $u_x^k$ is a finite complex Borel measure $\mu_x^k\in\mathscr M(K_x)$ of mass one, supported in $K_x(k)$, with
\begin{equation}\label{eq:mu-rep-main}
 E_k(x,z)=\int_{K_x(k)}e^{\ip{y}{z}}\,\dd\mu_x^k(y),\qquad
 V_kp(x)=\int_{K_x(k)}p(y)\,\dd\mu_x^k(y).
\end{equation}
For each compact $L\subset\K_*$ on which $R(k)$ is constant, one has the uniform estimate
\begin{equation}\label{eq:mu-TV-main}
 \sup_{k\in L}\sup_{x\in\R^d}\|\mu_x^k\|_{\mathrm{TV}}<\infty.
\end{equation}
If $k$ is real and nonnegative, then $\mu_x^k$ is a probability measure and $\|\mu_x^k\|_{\TV}=1$; in particular, we recover R\"osler's representation theorem \cite{Roesler99}. For each $I\subseteq\{1,\ldots,b\}$, the map
\[
 \K_I\longrightarrow\mathscr M(K_{x,I}),\qquad
 k\longmapsto\mu_x^k,
\]
is holomorphic in total variation norm.
\end{maintheorem}

\begin{maintheorem}[Absolute continuity and almost-everywhere equivalence]\label{thm:absolute-continuity}
Fix $I\subseteq\{1,\ldots,b\}$. For every $k\in\K_I$ and $x\in\R^d$, the measure of Theorem~\ref{thm:measure} satisfies
\begin{equation}\label{eq:AC-main}
 \mu_x^k\ll\lambda_{x,I},\qquad
 \dd\mu_x^k(y)=\rho_x^k(y)\,\dd\lambda_{x,I}(y),\qquad
 \rho_x^k\in L^1(K_{x,I},\lambda_{x,I}).
\end{equation}
For each fixed $x$, the map
\begin{equation}\label{eq:L1hol-main}
 \K_I\longrightarrow L^1(K_{x,I},\lambda_{x,I}),\qquad k\longmapsto\rho_x^k,
\end{equation}
is holomorphic, and for every compact $L\subset\K_I$,
\[
 \sup_{k\in L}\sup_{x\in\R^d}\|\rho_x^k\|_{L^1(K_{x,I},\lambda_{x,I})}<\infty.
\]
Writing $\sim$ for mutual absolute continuity, for every nonnegative real multiplicity $k\in\K_I$ and every $x\in\R^d$ we recover the equivalence announced in \cite[Theorem~1.1]{JiangJingLiuWang}:
\begin{equation}\label{eq:real-equivalence}
 \mu_x^k\sim\lambda_{x,I}.
\end{equation}
For these real multiplicities the measure is also the law of
\[
 \int_0^\infty e^{-s}X_s\,\dd s,
\]
where $X_0=x$ and $(X_s)_{s\ge0}$ is the chain on $G_Ix$ with generator
\[
 (Qf)(v)=\sum_{a\in R_+\cap R_I}k(a)\bigl(f(s_av)-f(v)\bigr).
\]
Moreover, for each fixed $x\in\R^d$,
\begin{equation}\label{eq:ae-equivalence}
 |\mu_x^k|\sim\lambda_{x,I}
\end{equation}
for Lebesgue-almost every $k\in\K_I$ in the complex coordinates indexed by $I$. The exceptional set may depend on $x$ and $I$. In particular, in both equivalence assertions the support is exactly $K_{x,I}$.

For every $k\in\K_I$, $\mu_x^k$ is absolutely continuous with respect to ambient Lebesgue measure if and only if $\mathscr A_{x,I}=\R^d$. This holds in particular if $R_I$ spans $\R^d$ and $x$ lies off the reflecting hyperplanes of $R_I$.
\end{maintheorem}

\begin{maintheorem}[Meromorphic distributional continuation]\label{thm:meromorphic}
For each fixed $x\in\R^d$, the map $k\mapsto u_x^k$ has a meromorphic continuation to all multiplicities in $\E'(\R^d)$, with support in $K_x$ in the following sense: near each $k_0$ there is a nonzero scalar polynomial $p_0$ such that $p_0(k)u_x^k$ extends holomorphically as a family supported in $K_x$.
\end{maintheorem}

\begin{maintheorem}[Necessary condition and one-parameter sharpness]\label{thm:sharpness}
Denote the total multiplicity by $\kappa(k)=\sum_{a\in R_+} k(a)$. If $k\in\K^{\mathrm{reg}}$ and $x\in\R^d$ lies off the reflecting hyperplanes, then
\[
 u_x^k\in\mathscr M(K_x) \quad\Longrightarrow\quad
 \Ree\kappa(k)>0\ \text{or}\ \kappa(k)=0.
\]
In particular, for a nonempty root system with one reflection class, identifying the multiplicity with its common value $k$, the exact condition for a regular multiplicity to admit a finite measure at such an $x$ is $\Ree k>0$ or $k=0$. For systems with several reflection classes, further necessary conditions are available. For $\xi\in\R^d$, put
\[
 \kappa_\xi(k)=\sum_{\substack{a\in R_+\\ \ip{a}{\xi}\ne0}} k(a).
\]
If $x$ separates the distinct points of $G\xi$, in the sense that the numbers $\ip{v}{x}$, $v\in G\xi$, are pairwise distinct, then
\begin{equation}\label{eq:wall-obstruction}
 u_x^k\in\mathscr M(K_x)\quad\Longrightarrow\quad
 \Ree\kappa_\xi(k)>0\ \text{or}\ \kappa_\xi(k)=0.
\end{equation}
For each fixed $\xi$, the separation condition holds on an open dense set of $x$.
\end{maintheorem}

\section{Preliminary results}\label{sec:prelim}

\subsection{Orbit matrices}\label{subsec:localconvergence}

On functions, write $(g\cdot f)(x)=f(g^{-1}x)$. With $\mathrm{Eu}_x=\sum_{\ell=1}^d x_\ell\partial_\ell$ denoting the Euler operator, summation in \eqref{eq:dunkl} gives the classical identity
\begin{equation}\label{eq:Q}
 Q_k=\sum_{a\in R_+}k(a)(s_a-1),\qquad
 \sum_{\ell=1}^{d}x_\ell T_{e_\ell}(k)=\mathrm{Eu}_x-Q_k.
\end{equation}
Along a reflection orbit, index vectors by $g\in G$ (allowing repeated orbit points) and set
\[
 \mathsf D(x,z)=\diag\bigl(\ip{gx}{z}\bigr)_{g\in G},
 \qquad
 (\mathsf Q_k F)_g=\sum_{a\in R_+} k(a)(F_{s_ag}-F_g).
\]
Since $g\mapsto s_ag$ permutes $G$, the Euclidean operator norm satisfies
\[
 \|\mathsf Q_k\|_{\mathrm{op}}\le 2\sum_{a\in R_+}|k(a)|.
\]

\subsection{An exponential-type estimate with a polynomial loss}

For $x\in\R^d$, the support function of the convex hull of its orbit is
\begin{equation}\label{eq:supportfunction}
 h_x(\zeta)=\max_{g\in G}\ip{gx}{\zeta},\qquad \zeta\in\R^d.
\end{equation}

For $\Ree k\ge0$, de Jeu \cite[Corollary~3.2(1)]{deJeu93} proved the estimate (see also \cite[eq.~(2.2)]{deJeuPW})
\[
 |E_k(x,z)|\le\sqrt{|G|}\,e^{h_x(\Ree z)}.
\]
For arbitrary regular multiplicities, the same exponential type holds with a polynomial loss.

\begin{lemma}[Uniform Paley--Wiener estimate]\label{lem:pw}
For every compact $U\subset\K^{\mathrm{reg}}$ and every fixed $x\in\R^d$, there exist constants $C>0$ and $N\in\N_0$ such that
\begin{equation}\label{eq:pw}
 |E_k(x,z)|\le C(1+|z|)^N e^{h_x(\Ree z)},
 \qquad k\in U,\quad z\in\C^d.
\end{equation}
The constant $C$ may also be chosen uniformly for $x$ in a compact subset of $\R^d$. More precisely, we may take
\[
 N=\left\lceil 2\sup_{k\in U}\sum_{a\in R_+}(\Ree k(a))_-\right\rceil,
 \qquad r_-:=\max\{0,-r\}\quad(r\in\R).
\]
\end{lemma}
\begin{proof}
Fix $x,z$ and let $F(t)=(E_k(tgx,z))_{g\in G}$. Evaluating \eqref{eq:Q} on the kernel and using \eqref{eq:eigen}, we obtain, for $t>0$,
\[
 t\frac{\dd}{\dd t}E_k(tgx,z)
 =t\ip{gx}{z}E_k(tgx,z)+(\mathsf Q_k F(t))_g.
\]
Thus $F$ satisfies the radial system (cf. \cite{deJeu93,RoeslerDeJeuAsymptotic})
\begin{equation}\label{eq:radialODE}
 F'(t)=\bigl(\mathsf D(x,z)+t^{-1}\mathsf Q_k\bigr)F(t),
 \qquad t>0.
\end{equation}
To estimate its growth, set
\[
 M=2\sup_{k\in U}\sum_{a\in R_+}(\Ree k(a))_-<\infty.
\]
For each $a\in R_+$, let $\mathsf S_a$ be the matrix of the involution $g\mapsto s_ag$. It is a self-adjoint unitary matrix, hence $-2I\le\mathsf S_a-I\le0$. Since $\mathsf Q_k=\sum_{a\in R_+}k(a)(\mathsf S_a-I)$, we have
\[
 \Ree(w^*\mathsf Q_kw)
 =\sum_{a\in R_+}\Ree k(a)\,w^*(\mathsf S_a-I)w
 \le 2\sum_{a\in R_+}(\Ree k(a))_-\|w\|^2
 \le M\|w\|^2.
\]
By the definitions of $\mathsf D$ and $h_x$, we also have
\[
 \Ree(w^*\mathsf D(x,z)w)\le h_x(\Ree z)\|w\|^2.
\]
Applying these two bounds to \eqref{eq:radialODE} yields
\[
 \begin{aligned}
 \frac{\dd}{\dd t}\|F(t)\|^2
 &=2\Ree(F(t)^*\mathsf D(x,z)F(t))
   +\frac{2}{t}\Ree(F(t)^*\mathsf Q_kF(t))\\
 &\le 2(h_x(\Ree z)+M/t)\|F(t)\|^2.
 \end{aligned}
\]
Integrating from $t_0=(1+|z|)^{-1}$ to $1$ yields
\[
 \|F(1)\|\le \|F(t_0)\|e^{(1-t_0)h_x(\Ree z)}t_0^{-M}.
\]
By homogeneity,
\[
 E_k(t_0gx,z)=E_k(gx,t_0z),\qquad |t_0z|\le1.
\]
Consequently, joint holomorphy gives $\|F(t_0)\|\le C_0$, uniformly for $k\in U$ and $x$ in a compact set. Moreover,
\[
 |t_0h_x(\Ree z)|\le |x|,\qquad t_0^{-M}\le(1+|z|)^{\lceil M\rceil}.
\]
Combining the bounds and taking the identity component of $F(1)$ gives
\[
 |E_k(x,z)|\le C_0e^{|x|}(1+|z|)^{\lceil M\rceil}e^{h_x(\Ree z)}.
\]
Thus \eqref{eq:pw} holds with $C=C_0e^{|x|}$ and $N=\lceil M\rceil$, uniformly for $x$ in compact sets.
\end{proof}

\subsection{Maserick's variation and the Fourier--Stieltjes algebra}\label{subsec:variation}

For a real Euclidean space $\mathscr{V}$ of finite dimension, let $B(\mathscr{V})$ denote the Fourier--Stieltjes algebra, with the positive Fourier sign:
\[
 \mathscr F_+\mu(\xi)=\int_{\mathscr{V}} e^{i\langle\xi,y\rangle}\,\dd\mu(y),\qquad
 \|\mathscr F_+\mu\|_{B(\mathscr{V})}=\|\mu\|_{\TV},
\]
where $\mu$ is a finite complex Borel measure. For a compactly supported distribution $u$ we likewise write $\mathscr F_+u(\xi)=\FL u(i\xi)$. For a finite matrix $F=(F_{ij})$ of functions in $B(\mathscr{V})$, write
\[
 \|F\|_{B,\infty}=\max_i\sum_j\|F_{ij}\|_{B(\mathscr{V})}.
\]
The related notation $\|Q\|_\infty$ for a constant matrix is the maximum absolute row sum.

For $a\in \mathscr{V}$, denote by $\mathsf T_a$ the translation $\mathsf T_af(\xi)=f(\xi+a)$. With $\Sigma_4=\{1,-1,i,-i\}$ set
\[
 \Delta_{\sigma,a}=\frac14\left(I+\frac{\sigma}{2}\mathsf T_a+\frac{\bar\sigma}{2}\mathsf T_{-a}\right),
 \qquad \tau=\{\Delta_{\sigma,a}:a\in \mathscr{V},\ \sigma\in\Sigma_4\}.
\]
The additive group $\mathscr{V}$ carries the involution $a^*=-a$. The general theory of positive definite functions on semigroups with involution is developed in \cite[Chapter~4]{BergChristensenRessel}; its connection with Maserick's theory of $\tau$-positive functions is studied in \cite[Section~2 and Proposition~3.1]{BergMaserick1984}. For a continuous function $f$ on $\mathscr{V}$ define the extended variation
\begin{equation}\label{eq:BV}
 \|f\|_{\mathrm{BV}_\tau}=\sup_{r\ge1,\ a_1,\ldots,a_r\in \mathscr{V}}
 \sum_{\sigma\in\Sigma_4^r}
 \left|(\Delta_{\sigma_1,a_1}\cdots\Delta_{\sigma_r,a_r}f)(0)\right|.
\end{equation}
For $\chi_y(\xi)=e^{i\langle\xi,y\rangle}$, one has
\[
 \Delta_{\sigma,a}\chi_y=\frac{1+\Ree(\sigma e^{i\langle a,y\rangle})}{4}\chi_y,
 \qquad \sum_{\sigma\in\Sigma_4}\Delta_{\sigma,a}=I.
\]
For each $a\in \mathscr{V}$, the operators $\{\Delta_{\sigma,a}:\sigma\in\Sigma_4\}$ form the group partition of unity of \cite[(1.2)$'$, p.~303, and p.~305]{Maserick1985}, with the coefficients as explicitly given in Remark~(ii), p.~306, of the same paper. The collection of all finite products of these partitions gives \eqref{eq:BV}, by \cite[(2.0)(iv), pp.~304--305]{Maserick1985}; repeated terms are counted with their multiplicities, as in the multinomial formula in Remark~(ii). A function $g$ on $\mathscr{V}$ is $\tau$-positive if
\[
 (\Delta_{\sigma_1,a_1}\cdots\Delta_{\sigma_r,a_r}g)(0)\ge0
 \qquad(r\ge1,\ a_j\in \mathscr{V},\ \sigma_j\in\Sigma_4).
\]
The evaluation is at the identity $0$. The operators in \cite[eq.~(1.8) and Proposition~3.1]{BergMaserick1984}, with semigroup absolute value $a\mapsto1$, are $2\Delta_{\sigma,a}$. Thus $\tau$-positivity is equivalent to positive definiteness on $\mathscr{V}$ (and implies boundedness). The factor $1/4$, however, is essential for the variation norm: it gives a partition of unity as in \cite[Remark~(ii), p.~306]{Maserick1985}.

The Euclidean form of Maserick's theorem is, for $f\in C(\mathscr{V})$,
\begin{equation}\label{eq:maserick-isometry}
 f\in B(\mathscr{V})\quad\Longleftrightarrow\quad\|f\|_{\mathrm{BV}_\tau}<\infty,
 \qquad
 \|f\|_{B(\mathscr{V})}=\|f\|_{\mathrm{BV}_\tau}\quad\text{if }f\in B(\mathscr{V}).
\end{equation}
Indeed, finite variation implies boundedness, since
\[
 \mathsf T_a=2(\Delta_{1,a}-\Delta_{-1,a})
             -2i(\Delta_{i,a}-\Delta_{-i,a}),
 \qquad |f(a)|\le2\|f\|_{\mathrm{BV}_\tau}.
\]
By \cite[Corollary~2.2 and Remark~(ii), pp.~305--306]{Maserick1985}, $f$ belongs to the complex span of bounded continuous $\tau$-positive functions; Remark~(ii) explicitly removes the boundedness hypothesis for groups with inverse involution. The passage from these positive definite functions to measures on the continuous semicharacters follows from the Bochner--Weil theorem, or from \cite[Theorem~A and Lemma~3.3]{Youssfi1998} with $S=\mathscr{V}$, $a^*=-a$ and absolute value $a\mapsto1$. The representation in Theorem~A of that paper relies on \cite[Theorem~B]{Youssfi1994}. In this setting the continuous semicharacters are precisely the characters $\chi_y$, $y\in \mathscr{V}$. Taking complex linear combinations of the corresponding positive measures, we obtain a finite complex measure $\mu$ on $\mathscr{V}$ such that $f=\mathscr F_+\mu$.

For the norm identity, let $\Gamma$ be the compact group of all characters of the discrete additive group underlying $\mathscr{V}$, with the topology of pointwise convergence. These are precisely the $\tau$-positive semicharacters in \cite[Theorem~2.1]{Maserick1985}: the involution forces modulus one, and conversely each such character is $\tau$-positive.

The map $j:\mathscr{V}\to\Gamma$, $j(y)=\chi_y$, is continuous and injective. On each compact ball it is a homeomorphism onto its compact image. Hence it is a Borel isomorphism onto its image, $j_*\mu$ is regular by inner regularity of $|\mu|$, and $\|j_*\mu\|_{\TV}=\|\mu\|_{\TV}$. Furthermore,
\[
 f(\xi)=\int_\Gamma\chi(\xi)\,\dd(j_*\mu)(\chi).
\]
By uniqueness and \cite[Theorem~2.1(i), (iv), p.~305]{Maserick1985}, $\|j_*\mu\|_{\TV}=\|f\|_{\mathrm{BV}_\tau}$. This proves the norm identity and the converse in \eqref{eq:maserick-isometry}. Continuity permits passage to the ordinary Euclidean dual; positivity of $f$ is not required.

In particular, if $f_n$ converges pointwise to a continuous function $f$, then
\begin{equation}\label{eq:lsc}
 \|f\|_{\mathrm{BV}_\tau}\le\liminf_{n\to\infty}\|f_n\|_{\mathrm{BV}_\tau}.
\end{equation}
Indeed, each sum in \eqref{eq:BV} depends on finitely many values of $f$. Alternatively, for measures with common compact support, the same limiting bounds follow by weak-$*$ compactness, Fourier uniqueness and lower semicontinuity of total variation. All limiting measure estimates below have this property. Thus these existence and norm bounds can be proved independently of the abstract characterization; Theorem~\ref{thm:criterion} uses the full equivalence and norm identity.

Products of Fourier--Stieltjes transforms correspond to convolution, and $f(c\,\cdot)$, $c>0$, has the same norm as $f$. Thus for compatible square matrices,
\begin{equation}\label{eq:algebra}
 \|FF'\|_{B,\infty}\le\|F\|_{B,\infty}\|F'\|_{B,\infty},
 \qquad \|F(c\,\cdot)\|_{B,\infty}=\|F\|_{B,\infty}.
\end{equation}
Convolution is submultiplicative in total variation. In particular, the product of the Fourier transform of an $L^1$ function with a member of $B(\mathscr{V})$ is again the Fourier transform of an $L^1$ function. This class is closed in $B(\mathscr{V})$, since absolutely continuous measures form a closed subspace in total variation.

\subsection{Finite-state estimates in the Fourier--Stieltjes algebra}\label{subsec:finite-state}

Let $S_0$ be a finite index set, with distinct points $v_i\in \mathscr{V}$ indexed by $S_0$. Let $Q(k)=(q_{ij}(k))$ be a continuous family of complex symmetric matrices on a parameter space, with zero row sums, such that $\Ree q_{ij}(k)>0$ on the edges of a fixed undirected graph and $q_{ij}(k)=0$ off these edges for $i\ne j$. For $\varnothing\ne S\subseteq S_0$, let $Q_S(k)$ be the principal submatrix (with original diagonal entries), and put
\[
 \gamma_S(k)=\lambda_{\min}\bigl(-\tfrac12(Q_S(k)+Q_S(k)^*)\bigr),\quad
 K_S=\conv\{v_i:i\in S\}.
\]
Let $U_t^S(k,\xi)$ be the solution of
\begin{equation}\label{eq:matrix-ode}
 \partial_t U_t^S=U_t^S\bigl(Q_S(k)+i e^{-t}\mathsf D_S(\xi)\bigr),\qquad
 U_0^S=I_S,\qquad \mathsf D_S(\xi)=\operatorname{diag}(\langle v_i,\xi\rangle)_{i\in S}.
\end{equation}

Fix a compact parameter set $L$. All constants in the following estimates may depend on $L$, the finite state set and the points $v_i$.

\begin{lemma}[Finite-time algebra bound and composition]\label{lem:finite-time}
For every $S\ne\varnothing$, $t\ge0$ and $k\in L$,
\begin{equation}\label{eq:finite-time}
 \|U_t^S(k,\cdot)\|_{B,\infty}\le e^{t\|Q_S(k)\|_\infty}.
\end{equation}
Its entries have representing measures supported in $(1-e^{-t})K_S$. Furthermore,
\begin{equation}\label{eq:composition}
 U_{t+s}^S(k,\xi)=U_t^S(k,\xi)\,U_s^S(k,e^{-t}\xi).
\end{equation}
\end{lemma}
\begin{proof}
Fix $S,k,t$, and take a partition $0=t_0<t_1<\cdots<t_N=t$ with mesh tending to zero. Put $h_j=t_{j+1}-t_j$ and $b_j=e^{-t_j}-e^{-t_{j+1}}$. The matrix product approximation to \eqref{eq:matrix-ode} is
\begin{equation}\label{eq:Trotter}
 U_t^{S,\pi}(k,\xi)=\prod_{j=0}^{N-1}
 \left(e^{h_jQ_S(k)}e^{i b_j \mathsf D_S(\xi)}\right),
\end{equation}
The factors are ordered from left to right by increasing $j$. For $\xi$ in a compact subset of $\mathscr{V}_{\C}=\mathscr{V}\otimes_{\R}\C$, both the exact propagator on $[t_j,t_{j+1}]$ and the corresponding factor equal
\[
 I+h_jQ_S+i b_j\mathsf D_S+O(h_j^2),
\]
uniformly in $j$. Uniform finite-time matrix bounds therefore give convergence to $U_t^S$ as the mesh tends to zero, locally uniformly in the complex spectral parameter.

For real $\xi$, the diagonal entries of $e^{i b_j\mathsf D_S(\xi)}$ are characters of norm one in $B(\mathscr{V})$. Hence \eqref{eq:algebra} gives
\[
 \|U_t^{S,\pi}(k,\cdot)\|_{B,\infty}
 \le\prod_{j=0}^{N-1}e^{h_j\|Q_S(k)\|_\infty}
 =e^{t\|Q_S(k)\|_\infty}.
\]
By \eqref{eq:lsc}, the bound passes to the limit (there are finitely many entries), and Maserick's theorem gives representing measures. For their support, take $\xi=-iz$, $z\in \mathscr{V}_{\C}$:
\[
 \|U_t^{S,\pi}(k,-iz)\|_\infty
 \le e^{t\|Q_S(k)\|_\infty}
 \exp\bigl((1-e^{-t})h_{K_S}(\Ree z)\bigr),
\]
Here $h_{K_S}(u)=\max_{i\in S}\ip{v_i}{u}$. Indeed each diagonal factor is bounded by $e^{b_jh_{K_S}(\Ree z)}$ and $\sum_j b_j=1-e^{-t}$. The bound passes to the entire limit; Paley--Wiener--Schwartz \cite{Hormander} and Fourier uniqueness give the claimed support.

Finally, both sides of \eqref{eq:composition} solve the same equation in $s$ with the same initial value at $s=0$.
\end{proof}

\begin{lemma}[Fourier contraction and gaps]\label{lem:contraction}
For $\xi\in \mathscr{V}$ and $t\ge0$,
\begin{equation}\label{eq:contraction}
 \|U_t^S(k,\xi)\|_{\op}\le e^{-\gamma_S(k)t}.
\end{equation}
If the graph induced by $S$ is connected and $|S|\ge2$, there exists $\eta>0$, uniform on $L$, such that $\gamma_T(k)\ge\gamma_S(k)+\eta$ for every nonempty proper subset $T\subsetneq S$.
\end{lemma}
\begin{proof}
The Hermitian part of $Q(k)$ is the real symmetric matrix $\Ree Q(k)$. By the zero row sums and the signs of the off-diagonal entries,
\[
 -w^*\Ree Q(k)w=\sum_{i<j}\Ree q_{ij}(k)|w_i-w_j|^2\ge0.
\]
Thus the negative Hermitian part of each $Q_S(k)$ is positive semidefinite, so $\gamma_S(k)\ge0$. For a row vector $w(t)=w_0 U_t^S(k,\xi)$, the diagonal term of \eqref{eq:matrix-ode} is skew-Hermitian. Consequently,
\[
 \frac{\dd}{\dd t}\|w(t)\|^2\le-2\gamma_S(k)\|w(t)\|^2,
\]
This proves \eqref{eq:contraction}. For connected $S$, Perron--Frobenius applied to a sufficiently large scalar shift of $\Ree Q_S(k)$ gives a simple smallest eigenvalue of $-\Ree Q_S(k)$ with strictly positive eigenvector. The Rayleigh quotient on a proper coordinate subspace cannot attain this eigenvalue, since its vectors have a zero coordinate. Hence $\gamma_T(k)>\gamma_S(k)$ for every nonempty proper $T$. Compactness of $L$, continuity of eigenvalues and finiteness of the subsets give the uniform gap.
\end{proof}

For $T\subseteq S$, let $\iota_{T,S}$ denote matrix extension by zero, with the empty contribution set to zero. Suppressing $k$ when convenient, define
\begin{equation}\label{eq:alt-sum}
 A_t^S(\xi)=\sum_{T\subseteq S}(-1)^{|S|-|T|}\iota_{T,S}U_t^T(\xi),
 \qquad B_t^S=U_t^S-A_t^S.
\end{equation}
Thus $B_t^S$ is a signed sum of propagators on proper subsets. Write
\[
 W_S=\operatorname{span}_{\R}\{v_i-v_j:i,j\in S\}.
\]

\begin{lemma}[Oscillatory block decoupling]\label{lem:decoupling}
If $|S|\ge2$, then for each fixed $a>0$ there is a constant $C_{a,L,S}$ such that
\begin{equation}\label{eq:alt-decay}
 \|A_a^S(k,\xi)\|_{\op}\le C_{a,L,S}(1+|\xi|)^{-1},\qquad k\in L,\quad \xi\in W_S.
\end{equation}
\end{lemma}
\begin{proof}
For $\xi\in W_S$, put $d_i=\langle v_i,\xi\rangle$. Compactness of the unit sphere of $W_S$ gives
\[
 \max_{i\in S}d_i-\min_{i\in S}d_i\ge c_S|\xi|,\qquad c_S>0.
\]
Indeed, vanishing of the left-hand side implies $\xi\perp W_S$, hence $\xi=0$. For $|\xi|\ge1$, order the $d_i$ and split $S$ at a largest consecutive gap into nonempty subsets $S_1,S_2$. Thus
\begin{equation}\label{eq:freq-gap}
 |d_i-d_j|\ge\frac{c_S}{|S|-1}|\xi|,
 \qquad i\in S_1,\quad j\in S_2.
\end{equation}
We estimate the error from removing cross-block entries of $Q_T$, uniformly for $T\subseteq S$. For $T\ne\varnothing$, set
\[
 T_\ell=T\cap S_\ell,\qquad
 Q_T^0=\iota_{T_1,T}Q_{T_1}+\iota_{T_2,T}Q_{T_2}.
\]
Replacing $Q_T$ by $Q_T^0$ in \eqref{eq:matrix-ode} gives the block-diagonal propagator $U_t^{T,0}$ with blocks $U_t^{T_1},U_t^{T_2}$.

Set $b(t)=1-e^{-t}$ and $Z(t)=U_t^T e^{-ib(t)\mathsf D_T(\xi)}$. The differential equation becomes
\begin{equation}\label{eq:interaction}
 Z'(t)=Z(t)C(t),\qquad C(t)=e^{ib(t)\mathsf D_T(\xi)}Q_Te^{-ib(t)\mathsf D_T(\xi)}.
\end{equation}
Similarly, $Z^0(t)=U_t^{T,0}e^{-ib(t)\mathsf D_T(\xi)}$ solves the system with $C^0(t)$ obtained by replacing $Q_T$ by $Q_T^0$. The conjugating exponentials are unitary for real $\xi$; hence both coefficient matrices are uniformly bounded on $[0,a]$. Put
\[
 J(t)=\int_0^t(C(s)-C^0(s))\,\dd s.
\]
Only cross-block entries can be nonzero. Each is $q_{ij}$ times an integral of the form
\[
 \int_0^t e^{i(d_i-d_j)(1-e^{-s})}\,\dd s.
\]
For $\omega=d_i-d_j\ne0$, integration by parts gives
\[
 \int_0^t e^{i\omega(1-e^{-s})}\,\dd s
 =\frac{[e^se^{i\omega(1-e^{-s})}]_0^t
       -\int_0^t e^se^{i\omega(1-e^{-s})}\,\dd s}{i\omega}.
\]
Its modulus is bounded by $2e^a/|\omega|$. Thus \eqref{eq:freq-gap} yields
\begin{equation}\label{eq:primitive}
 \sup_{0\le t\le a}\|J(t)\|_{\op}\le C|\xi|^{-1}.
\end{equation}
Let $W^0(s,t)$ be the propagator from $s$ to $t$ for the right matrix equation with coefficient $C^0$. Duhamel's formula yields
\[
 Z(a)-Z^0(a)=\int_0^a Z(s)J'(s)W^0(s,a)\,\dd s.
\]
The matrices $Z(s)$ and $W^0(s,a)$ are uniformly bounded independently of $\xi$. So are their derivatives, since
\[
 Z'=ZC,\qquad \partial_s W^0(s,a)=-C^0(s)W^0(s,a).
\]
Integration by parts in the preceding Duhamel integral and \eqref{eq:primitive} therefore yield
\[
 \|Z(a)-Z^0(a)\|_{\op}\le C|\xi|^{-1}.
\]
Right multiplication by the unitary matrix $e^{ib(a)\mathsf D_T}$ preserves the operator norm. We obtain
\begin{equation}\label{eq:block-est}
 \left\|U_a^T-\sum_{\ell=1}^2\iota_{T_\ell,T}U_a^{T_\ell}\right\|_{\op}
 \le C|\xi|^{-1}.
\end{equation}
This estimate is also valid for $T=\varnothing$, with zero terms.

Now sum \eqref{eq:block-est} with the signs of \eqref{eq:alt-sum}. In the first block, fix $J\subseteq S_1$. The coefficient of $\iota_{J,S}U_a^J$ is
\[
 \sum_{I\subseteq S_2}(-1)^{|S|-|J|-|I|}
 =(-1)^{|S|-|J|}(1-1)^{|S_2|}=0.
\]
The second block cancels in the same way. Hence only the $O(|\xi|^{-1})$ remainders remain in $A_a^S$. For $|\xi|<1$, boundedness follows from \eqref{eq:contraction} and the finite sum \eqref{eq:alt-sum}. This proves \eqref{eq:alt-decay}.
\end{proof}

\begin{lemma}[Finite-state Fourier--Stieltjes estimate]\label{lem:matrix-BV}
Assume the setting of this subsection: $Q(k)$ is a continuous family of complex symmetric matrices with zero row sums and strictly positive real parts on the edges of a fixed undirected graph, with zero off-diagonal entries elsewhere. For each nonempty $S\subseteq S_0$ and each compact parameter set $L$ there is $C_{L,S}$ such that
\begin{equation}\label{eq:main-B-bound}
 \|U_t^S(k,\cdot)\|_{B,\infty}\le C_{L,S}e^{-\gamma_S(k)t},\qquad k\in L,\quad t\ge0.
\end{equation}
Each entry is the Fourier transform of a finite complex measure supported in $(1-e^{-t})K_S$. In particular, $U_t^{S_0}$ is uniformly bounded in Fourier--Stieltjes norm for $t\ge0$. If the graph on $S_0$ is connected and $|S_0|\ge2$, then for some $t_*>0$ we also have the decomposition
\begin{equation}\label{eq:matrix-decomposition-main}
 U_{t_*}^{S_0}=P_{t_*}+R_{t_*},\qquad
 \|R_{t_*}\|_{B,\infty}\le\tfrac12,
\end{equation}
where, after translating the points by one of them, the entries of $P_{t_*}$ are Fourier transforms of integrable functions on the linear span of the translated points. 
\end{lemma}
\begin{proof}
We proceed by induction over $|S|$. For $S=\{i\}$,
\[
 U_t^S=e^{tq_{ii}}e^{i(1-e^{-t})\langle v_i,\xi\rangle},\qquad
 \|U_t^S\|_{B,\infty}=e^{-\gamma_S t}.
\]
If the graph on $S$ is disconnected, $U_t^S$ is block diagonal and $\gamma_S$ is the minimum over its connected components. Apply induction to those components. Hence assume $S$ connected, $|S|\ge2$, and write
\[
 \gamma=\gamma_S(k),\qquad U_t=U_t^S,\qquad A_t=A_t^S,\qquad B_t=B_t^S.
\]

By \eqref{eq:alt-sum}, $B_t$ is a finite signed sum of the $U_t^T$ for proper nonempty $T$. The induction hypothesis and Lemma~\ref{lem:contraction} imply
\begin{equation}\label{eq:bad-bound}
 \|B_t\|_{B,\infty}\le C e^{-(\gamma+\eta)t},
\end{equation}
uniformly for $k\in L$. Choose $a>0$ large enough that there exist $0<\vartheta<1$ and $C_0<\infty$ with
\[
 e^{\gamma a}\|B_a\|_{B,\infty}\le\vartheta,
 \qquad e^{\gamma a}\|A_a\|_{B,\infty}\le C_0.
\]
The second bound follows from \eqref{eq:finite-time} and \eqref{eq:alt-sum}. Fix an integer $m$ with $2m>\dim W_S$. For $\ell\ge m$ and $t_*=\ell a$, iterate \eqref{eq:composition}:
\[
 U_{t_*}(\xi)=\prod_{j=0}^{\ell-1}\big(A_a(e^{-ja}\xi)+B_a(e^{-ja}\xi)\big)
 =P_{t_*}(\xi)+R_{t_*}(\xi),
\]
Here $P_{t_*}$ sums the products with at least $m$ factors of type $A$, and $R_{t_*}$ the remaining products. By the algebra property \eqref{eq:algebra},
\[
 e^{\gamma t_*}\|R_{t_*}\|_{B,\infty}
 \le\sum_{j=0}^{m-1}\binom{\ell}{j}C_0^j\vartheta^{\ell-j}.
\]
As $\ell\to\infty$, the bound tends to zero uniformly in $k\in L$. We can therefore fix $t_*$ such that
\begin{equation}\label{eq:small-R}
 \|R_{t_*}\|_{B,\infty}\le\tfrac12 e^{-\gamma t_*}.
\end{equation}
On the other hand, each term of $P_{t_*}$ has at least $m$ factors satisfying \eqref{eq:alt-decay}. Since the dilation factors are fixed and positive,
\begin{equation}\label{eq:smooth-P}
 \|P_{t_*}(\xi)\|_{\op}\le C_{t_*}(1+|\xi|)^{-m},\qquad \xi\in W_S.
\end{equation}
For $t\ge t_*$, use the composition law once more:
\[
 U_t(\xi)=R_{t_*}(\xi)U_{t-t_*}(e^{-t_*}\xi)+Z_t(\xi),
 \qquad Z_t(\xi)=P_{t_*}(\xi)U_{t-t_*}(e^{-t_*}\xi).
\]
The contraction bound and \eqref{eq:smooth-P} give
\begin{equation}\label{eq:Z-decay}
 \|Z_t(\xi)\|_{\op}\le C_{t_*}(1+|\xi|)^{-m}e^{-\gamma(t-t_*)},\qquad \xi\in W_S.
\end{equation}
To obtain a variation estimate, translate the points by $-v_{i_*}$, $i_*\in S$. This multiplies every $U_t^T$ by the same character $e^{-i(1-e^{-t})\langle v_{i_*},\xi\rangle}$, preserving the norms. Thus assume $0\in K_S\subset W_S$. By Lemma~\ref{lem:finite-time}, the entries of all $U_t^T$ have measures on $(1-e^{-t})K_S$. By convexity, the products and dilations defining $Z_t$ give the same support for its entries, contained in $K_S$.

Since $2m>\dim W_S$, Plancherel applied to \eqref{eq:Z-decay} gives $L^2(W_S)$ densities for the entries of $Z_t$, by Fourier uniqueness. Their norms are bounded by $Ce^{-\gamma(t-t_*)}$. For each such density $g$, Cauchy--Schwarz gives
\[
 \|g\|_1\le\lambda_{W_S}(K_S)^{1/2}\|g\|_2.
\]
Consequently,
\[
 \|Z_t\|_{B,\infty}\le C_1e^{-\gamma(t-t_*)}.
\]
At $t=t_*$, $Z_{t_*}=P_{t_*}$, so its entries have integrable densities in the translated direction space. For $S=S_0$, the zero row sums give $\gamma_{S_0}=0$, and \eqref{eq:small-R} yields \eqref{eq:matrix-decomposition-main}. For general $S$, submultiplicativity and \eqref{eq:small-R} give
\[
 \|U_t\|_{B,\infty}\le\tfrac12 e^{-\gamma t_*}\|U_{t-t_*}\|_{B,\infty}
 +C_1 e^{-\gamma(t-t_*)}.
\]
Let $N(t;k)=e^{\gamma t}\|U_t\|_{B,\infty}$. The inequality becomes
\[
 N(t;k)\le\tfrac12 N(t-t_*;k)+C_1e^{\gamma t_*}.
\]
The last term is uniformly bounded on $L$, and Lemma~\ref{lem:finite-time} bounds $N(s;k)$ uniformly for $0\le s\le t_*$. Iteration proves the assertion for all $t\ge0$, completing the induction.
\end{proof}

\section{Proofs of the main results}\label{sec:proofs}

\begin{proof}[Proof of Theorem~\ref{thm:distribution}]
\emph{Distributional representation.}
Fix $x\in\R^d$. For regular $k$, Lemma~\ref{lem:pw} and Paley--Wiener--Schwartz \cite{Hormander} give a unique compactly supported distribution $u_x^k$ such that
\[
 \supp u_x^k\subseteq K_x,\qquad \FL u_x^k(z)=E_k(x,z).
\]
By compact support, we may differentiate under the distributional pairing. Thus \eqref{eq:kernel} yields
\[
 \ip{u_x^k}{y^\nu}
 =\left.\partial_z^\nu\FL u_x^k(z)\right|_{z=0}
 =V_k[y^\nu](x),
 \qquad \nu\in\N_0^d.
\]
The moment identity in \eqref{eq:distrep} follows by linearity.

\smallskip\noindent\emph{Strong distribution-valued holomorphy.}
For a smooth test function $\varphi$ of compact support, Fourier inversion gives
\begin{equation}\label{eq:fourierpair}
 \ip{u_x^k}{\varphi}
 =(2\pi)^{-d}\int_{\R^d}E_k(x,i\xi)\widehat\varphi(\xi)\,\dd\xi.
\end{equation}
Rapid decay of $\widehat\varphi$ justifies applying the compactly supported distribution to the Fourier integral. For $\varphi\in C^\infty(\R^d)$, replace $\varphi$ by $\chi\varphi$, with a fixed cutoff $\chi=1$ near $K_x$.

Let $U$ be a closed parameter polydisc contained in $\K^{\mathrm{reg}}$. By \eqref{eq:pw} and the usual Fourier seminorm estimate obtained with $(1-\Delta)^m$,
\[
 |E_k(x,i\xi)|\le C(1+|\xi|)^N,\qquad
 |\widehat{\chi\varphi}(\xi)|\le
 C_m(1+|\xi|^2)^{-m}
 \max_{|\alpha|\le 2m}\sup_{y\in\supp\chi}|\partial^\alpha\varphi(y)|.
\]
Choose $m$ such that $2m>N+d$ and set
\[
 \mathfrak p(\varphi)=\max_{|\alpha|\le 2m}\sup_{y\in\supp\chi}|\partial^\alpha\varphi(y)|.
\]
The product of the preceding bounds has an integrable majorant:
\[
 \int_{\R^d}(1+|\xi|)^N(1+|\xi|^2)^{-m}\,\dd\xi<\infty.
\]
Consequently,
\[
 \sup_{k\in U}|\ip{u_x^k}{\varphi}|\le C_U \mathfrak p(\varphi)
\]
Here $\mathfrak p$ is a continuous seminorm on $C^\infty(\R^d)$. The same majorant gives continuity by dominated convergence. Moreover, for a triangle $\mathscr T$ in a parameter coordinate line inside $U$, Fubini and scalar holomorphy yield
\[
 \int_{\partial\mathscr T}\ip{u_x^k}{\varphi}\,\dd k_j
 =(2\pi)^{-d}\int_{\R^d}\widehat{\chi\varphi}(\xi)
 \left(\int_{\partial\mathscr T}E_k(x,i\xi)\,\dd k_j\right)\dd\xi=0.
\]
Morera's theorem and separate holomorphy therefore give joint scalar holomorphy.

For strong holomorphy, let $U$ have center $k^0$ and radii $R_j>0$, $1\le j\le b$. The scalar Taylor expansion is
\[
 \ip{u_x^k}{\varphi}=\sum_{\beta\in\N_0^b}c_\beta(\varphi)(k-k^0)^\beta.
\]
By Cauchy's formula, the coefficients satisfy
\[
 |c_\beta(\varphi)|\le C_U \mathfrak p(\varphi)\prod_{j=1}^bR_j^{-\beta_j}.
\]
Thus each $c_\beta$ is a distribution supported in $K_x$: it is linear in $\varphi$ and vanishes on functions vanishing near $K_x$. For any bounded $\mathscr B\subset C^\infty(\R^d)$ and radii $0<r_j<R_j$,
\[
 \sum_{\beta\in\N_0^b}\sup_{\varphi\in\mathscr B}|c_\beta(\varphi)|
 \prod_jr_j^{\beta_j}
 \le C_U\sup_{\varphi\in\mathscr B}\mathfrak p(\varphi)
 \prod_{j=1}^b(1-r_j/R_j)^{-1}<\infty
\]
Consequently, the distribution-valued expansion
\[
 u_x^k=\sum_{\beta\in\N_0^b}c_\beta(k-k^0)^\beta
\]
converges locally uniformly on bounded sets of test functions, proving strong holomorphy.
\end{proof}

\begin{proof}[Proof of Theorem~\ref{thm:criterion}]
For each regular multiplicity, the representation \eqref{eq:distrep} gives
\[
 E_k(x,i\xi)=\mathscr F_+u_x^k(\xi).
\]
If $u_x^k$ is a finite measure, \eqref{eq:maserick-isometry} gives
\[
 \|E_k(x,i\,\cdot)\|_{\mathrm{BV}_\tau}=\|u_x^k\|_{\TV}<\infty.
\]
Conversely, if \eqref{eq:measure-criterion} holds, continuity and \eqref{eq:maserick-isometry} give a finite measure with Fourier transform $E_k(x,i\,\cdot)$. Fourier injectivity identifies this measure with $u_x^k$, including its support in $K_x$.

We next prove the complex Hausdorff moment criterion \eqref{eq:bernstein-criterion} (cf. \cite{Maserick1977}). Let $C_x$ be a closed cube of positive side length containing $K_x$, with Bernstein basis $b_{\nu,m}$. If $u_x^k$ is a measure, nonnegativity and the partition of unity property give
\[
 \sum_{\nu}|V_k b_{\nu,m}(x)|
 \le\int_{C_x}\sum_\nu b_{\nu,m}(y)\,\dd|u_x^k|(y)
 =\|u_x^k\|_{\TV}.
\]
Conversely, suppose the supremum in \eqref{eq:bernstein-criterion} is $M<\infty$. Let $y_{\nu,m}$ be the grid points in $C_x$. For any polynomial $p$, its Bernstein approximants $\sum_{\nu}p(y_{\nu,m})b_{\nu,m}$ converge coefficientwise to $p$ in a fixed finite-dimensional polynomial space (for $m$ at least its degree in each variable). Therefore
\[
 |V_kp(x)|=\lim_{m\to\infty}\left|\sum_{\nu}p(y_{\nu,m})V_k b_{\nu,m}(x)\right|
 \le M\|p\|_{C(C_x)}.
\]
Polynomial density and Riesz representation give a measure on $C_x$ of variation at most $M$. Its Fourier--Laplace transform and that of $u_x^k$ are entire with identical Taylor coefficients at zero, hence coincide. Fourier injectivity identifies the measure with $u_x^k$. Together with the preceding upper bound on the moment sums, this proves \eqref{eq:bernstein-criterion} and the norm identity.
\end{proof}

\begin{proof}[Proof of Theorem~\ref{thm:measure}]
\emph{Uniform bounded variation and the subgroup $G(k)$.}
Let $L\subset\K_*$ be compact, with $R(k)=R_0$ fixed and $G_0=G(k)$ on $L$. Only roots in $R_0$ contribute to the radial system, so its restriction to $G_0$ is closed, with orbit matrix
\[
 (Q(k)F)_g=\sum_{a\in R_+\cap R_0}k(a)(F_{s_ag}-F_g),
 \qquad g\in G_0.
\]
Write $\mathsf D_0(x,z)=\diag(\ip{gx}{z})_{g\in G_0}$ for the corresponding diagonal matrix.
The matrix $Q(k)$ is symmetric with zero row sums and strictly positive real parts on its nonzero off-diagonal entries. Its graph is fixed and connected because the reflections in $R_0$ generate $G_0$. If $G_0=\{e\}$, then $k=0$ and $E_0(x,z)=e^{\ip{x}{z}}$; the argument below also applies.

Regard $G_0$ as distinct points of $\operatorname{End}(\R^d)$ with the Hilbert--Schmidt inner product. Lemma~\ref{lem:matrix-BV} gives a matrix Fourier--Stieltjes bound $C_L$ independent of $t\ge0$ and $k\in L$. For $x\in\R^d$, the map
\[
 \Pi_x:\operatorname{End}(\R^d)\longrightarrow\R^d,
 \qquad \Pi_x(X)=Xx
\]
sends $g$ to $gx$. The orbit propagator $U_t^x(k,\xi)$ is therefore the group propagator composed with $\Pi_x^*$ in the spectral variable. Pushforward of measures (or restriction of shifts in \eqref{eq:BV}) cannot increase the Fourier--Stieltjes norm. Hence
\begin{equation}\label{eq:uniform-orbit}
 \sup_{k\in L,\ t\ge0,\ x\in\R^d}\|U_t^x(k,\cdot)\|_{B,\infty}\le C_L.
\end{equation}
In particular, the bound is independent of collisions among the orbit points.

Let $F(r,\xi)=(E_k(rgx,i\xi))_{g\in G_0}$. By the Euler identity and the Dunkl eigenfunction equations,
\[
 r\,\partial_r F(r,\xi)=(Q(k)+ir\mathsf D_0(x,\xi))F(r,\xi).
\]
Equivalently, at $r=e^{-t}$,
\[
 \partial_t F(e^{-t},\xi)=-(Q(k)+ie^{-t}\mathsf D_0(x,\xi)) F(e^{-t},\xi).
\]
The matrix equation \eqref{eq:matrix-ode} therefore gives
\begin{equation}\label{eq:product}
 \frac{\dd}{\dd t}\bigl(U_t^x(k,\xi) F(e^{-t},\xi)\bigr)=0,
 \qquad F(1,\xi)=U_t^x(k,\xi)F(e^{-t},\xi).
\end{equation}
By normalization and Fourier contraction, for real $\xi$,
\[
 F(e^{-t},\xi)\longrightarrow\mathbf1\quad(t\to\infty),
 \qquad \|U_t^x(k,\xi)\|_{\op}\le1.
\]
Thus
\begin{equation}\label{eq:pointwise-limit}
 F(1,\xi)=\lim_{t\to\infty}U_t^x(k,\xi)\mathbf1.
\end{equation}
By \eqref{eq:uniform-orbit} and lower semicontinuity \eqref{eq:lsc}, each component of $F(1,\xi)$ has variation at most $C_L$. The identity component gives
\[
 \sup_{k\in L}\sup_{x\in\R^d}\|E_k(x,i\,\cdot)\|_{\mathrm{BV}_\tau}\le C_L<\infty.
\]
Taking $L=\{k\}$ proves both criteria throughout $\K_*$. By Maserick's theorem and Fourier uniqueness, the representing measure is $u_x^k$, and the norm identity yields \eqref{eq:mu-TV-main}. Normalization at $z=0$ gives mass one.

For the support, the radial system with complex spectral variable $z$ is also closed on $G_0$. In Lemma~\ref{lem:pw}, replace $G$ by $G_0$ and use
\[
 h_{K_x(k)}(\zeta)=\max_{g\in G_0}\ip{gx}{\zeta}.
\]
The resulting exponential-type estimate and Paley--Wiener--Schwartz give $\supp\mu_x^k\subseteq K_x(k)$. Hence \eqref{eq:mu-rep-main} follows from \eqref{eq:distrep}.

\smallskip\noindent\emph{Recovery of R\"osler's positivity theorem.}
For real $k\ge0$, $k\in\K_*$ and $Q(k)$ has nonnegative off-diagonal entries. Choose $c\ge\max_g(-q_{gg})$. Since $Q(k)+cI$ is entrywise nonnegative, for $h\ge0$,
\[
 e^{hQ(k)}=e^{-ch}\sum_{n=0}^{\infty}
                \frac{h^n(Q(k)+cI)^n}{n!}
\]
is entrywise nonnegative. Moreover, $Q(k)\mathbf1=0$ gives $e^{hQ(k)}\mathbf1=\mathbf1$, so $e^{hQ(k)}$ is stochastic for $h\ge0$.

For the orbit $gx$, $g\in G_0$ (allowing repetitions), the factors in \eqref{eq:Trotter} are Fourier transforms of the matrices of measures
\[
 \big((e^{h_jQ(k)})_{gh}\delta_0\big)_{g,h\in G_0},
 \qquad \diag(\delta_{b_jgx})_{g\in G_0}.
\]
Matrix multiplication corresponds to matrix convolution of measures. Thus each product represents a matrix of positive measures with row masses one, and
\[
 \|U_t^{x,\pi}(k,\cdot)\|_{B,\infty}=1.
\]
Passing to the limit, \eqref{eq:lsc} gives $\|U_t^x(k,\cdot)\|_{B,\infty}\le1$. By \eqref{eq:pointwise-limit} and \eqref{eq:lsc},
\[
 \|E_k(x,i\,\cdot)\|_{\mathrm{BV}_\tau}\le1.
\]
Since the measure has mass one, Maserick's norm identity gives
\[
 1=\mu_x^k(K_x(k))\le\|\mu_x^k\|_{\TV}
    =\|E_k(x,i\,\cdot)\|_{\mathrm{BV}_\tau}\le1.
\]
Equality forces the polar density of $\mu_x^k$ relative to its total variation to equal one almost everywhere. Hence $\mu_x^k$ is a probability measure. By \eqref{eq:mu-rep-main},
\[
 p\ge0\text{ on }K_x(k)\quad\Longrightarrow\quad V_kp(x)\ge0
\]
for every real polynomial $p$; cf. \cite[Corollary~1.2]{JiangJingLiuWang}. This proves R\"osler's positivity theorem, including vanishing multiplicities, without invoking it.

\smallskip\noindent\emph{Recovery of the original formulation of the integral representation.}
For $r>0$, set $B_r=\{y\in\R^d:|y|\le r\}$ and consider R\"osler's algebra of series of homogeneous polynomials
\[
 A_r=\left\{f=\sum_{n\ge0}f_n:\ f_n\in\Pp_n,
             \ \sum_{n\ge0}\|f_n\|_{C(B_r)}<\infty\right\}.
\]
For $k\in\K_*$, let $C_k=\sup_x\|\mu_x^k\|_{\mathrm{TV}}<\infty$ by \eqref{eq:mu-TV-main}; for real $k\ge0$ one has $C_k=1$. Since $K_x(k)\subseteq B_r$ whenever $x\in B_r$, the moment identity gives
\[
 \|V_k f_n\|_{C(B_r)}\le C_k\|f_n\|_{C(B_r)}.
\]
As $V_k f_n\in\Pp_n$, the operator extends boundedly to $A_r$, with norm at most $C_k$. Uniform convergence of the series on $B_r$ and the measure identity give
\[
 V_kf(x)=\sum_{n\ge0}V_kf_n(x)=\int_{K_x(k)} f(y)\,\dd\mu_x^k(y),\qquad x\in B_r.
\]
This gives the representation on $A_{|x|}$ for $x\ne0$, and evaluation at zero for $x=0$. Homogeneity and reflection equivariance of the kernel, with Fourier--Laplace uniqueness, give
\[
 \mu_{r x}^k=(y\mapsto ry)_*\mu_x^k,\qquad
 \mu_{gx}^k=g_*\mu_x^k\quad(r>0,\ g\in G),
\]
Equivariance follows from the Dunkl eigenfunction equations and uniqueness. Moreover, $x\mapsto\mu_x^k$ is weakly continuous: on each bounded ball the supports lie in a common compact ball, the variations are uniformly bounded, and the polynomial moments $V_kp(x)$ are continuous. Polynomial density gives continuity for every continuous test function on that ball.
Thus we recover \cite[Theorems~1.1--1.2]{Roesler99} and the series extension in \cite[Corollary~1.2]{JiangJingLiuWang}. For real $k\ge0$, the kernel is positive at real arguments and $E_k(x,i\,\cdot)$ and its $G$-average are positive definite. Differentiating under the integral for $k\in\K_*$ gives
\[
 |\partial_z^\nu E_k(x,z)|\le C_k|x|^{|\nu|}
 \exp\left(\max_{g\in G(k)}\ip{gx}{\Ree z}\right),
\]
with $C_k=1$ in the nonnegative real case. By symmetry, for $z\in\R^d$ and $w\in\C^d$ we also have
\[
 |\partial_w^\nu E_k(w,z)|\le C_k|z|^{|\nu|}
 \exp\left(\max_{g\in G(k)}\ip{gz}{\Ree w}\right).
\]
For real $k\ge0$, these estimates and positivity recover \cite[Proposition~5.1 and Corollaries~5.2--5.3]{Roesler99}. Theorem~\ref{thm:absolute-continuity} gives the exact support, strengthening \cite[Corollary~5.4]{Roesler99}.

\smallskip\noindent\emph{Holomorphy in total variation norm.}
Fix $I\subseteq\{1,\ldots,b\}$. For $k\in\K_I$, the measures are supported in the fixed polytope $K_{x,I}$. For $f\in C(K_{x,I})$, choose smooth restrictions $f_n\to f$ uniformly. Their pairings are holomorphic by Theorem~\ref{thm:distribution}. For every compact $L\subset\K_I$, \eqref{eq:mu-TV-main} gives
\[
 \sup_{k\in L}\left|\int_{K_{x,I}}(f_n-f)\,\dd\mu_x^k\right|
 \le\|f_n-f\|_\infty\sup_{k\in L}\|\mu_x^k\|_{\mathrm{TV}}\to0.
\]
Thus $k\mapsto\int f\,\dd\mu_x^k$ is holomorphic for every $f\in C(K_{x,I})$. This predual separates points of $\mathscr M(K_{x,I})$, and \eqref{eq:mu-TV-main} gives local boundedness. The weak-to-strong holomorphy criterion \cite[Theorem~3.1]{ArendtNikolski} in each parameter coordinate and the Banach-valued Hartogs theorem yield total variation holomorphy on $\K_I$.
\end{proof}

\begin{proof}[Proof of Theorem~\ref{thm:absolute-continuity}]
Fix $I\subseteq\{1,\ldots,b\}$ and $x\in\R^d$, and write
\[
 K=K_{x,I},\qquad \mathscr A=\mathscr A_{x,I},\qquad
 \lambda=\lambda_{x,I},\qquad m=|I|.
\]
Since $R_I$ is $G_I$-invariant, the radial equations on $G_Ix$ form a closed system even when some multiplicities vanish.

\smallskip\noindent\emph{Absolute continuity and holomorphy of the densities.}
If $K=\{x\}$, then $\mu_x^k=\delta_x$ and the chain on $G_Ix$ is constant, giving all assertions (in particular for $I=\varnothing$). Hence assume $\dim\mathscr A>0$, so $m\ge1$, and fix $k\in\K_I$.

Take $S_0$ to index the distinct points $v_i=g_i x$ of $G_Ix$, with the induced matrix
\[
 q_{ij}=
 \sum_{\substack{\alpha\in R_+\cap R_I\\s_\alpha v_i=v_j}}k(\alpha)\quad(i\ne j),
 \qquad q_{ii}=-\sum_{j\ne i}q_{ij}.
\]
The associated graph is connected since the reflections in $R_I$ generate $G_I$. Moreover $Q$ is symmetric with zero row sums and strictly positive real parts on its nonzero off-diagonal entries. Fix $v_*$ in the orbit and put
\[
 W=\operatorname{span}_{\R}\{v_i-v_*\},\qquad w_i=v_i-v_*.
\]
The translated polytope is compact in $W$ and contains zero. Let
\[
 f_i(\xi)=e^{-i\langle v_*,\xi\rangle}E_k(v_i,i\xi),\qquad \xi\in W.
\]
By Theorem~\ref{thm:measure}, the $f_i$ are Fourier transforms of finite measures on $W$. Homogeneity gives $E_k(e^{-t}v_i,i\xi)=E_k(v_i,ie^{-t}\xi)$. Thus for the propagator of the translated points $w_i$, \eqref{eq:product} becomes
\begin{equation}\label{eq:fixed-point}
 f(\xi)=U_t(k,\xi) f(e^{-t}\xi).
\end{equation}
Indeed the unshifted propagator differs by the scalar factor $e^{i(1-e^{-t})\langle v_*,\xi\rangle}$, which cancels the phase factors in \eqref{eq:product}.

Apply Lemma~\ref{lem:matrix-BV} to $L=\{k\}$ and the translated orbit. Since $\gamma_{S_0}=0$, choose $t_*$ with
\[
 U_{t_*}=P_{t_*}+R_{t_*},\qquad \|R_{t_*}\|_{B,\infty}\le\tfrac12.
\]
By \eqref{eq:smooth-P}, the entries of $P_{t_*}$ have $L^2$ Fourier inverses on $W$, hence $L^1$ densities by compact support. On vectors of functions in $B(W)$ define
\[
 (\mathsf R h)(\xi)=R_{t_*}(\xi)h(e^{-t_*}\xi),\qquad
 (\mathsf P h)(\xi)=P_{t_*}(\xi)h(e^{-t_*}\xi).
\]
Equip the vector space with $\|h\|=\max_i\|h_i\|_{B(W)}$. Then \eqref{eq:algebra} gives $\|\mathsf R\|\le1/2$. By the convolution property, $\mathsf P$ maps into the closed subspace of vectors of Fourier transforms of $L^1(W)$ functions, which $\mathsf R$ preserves. Therefore \eqref{eq:fixed-point} implies, for every $n\ge1$,
\[
 f=\sum_{j=0}^{n-1}\mathsf R^j\mathsf P f+\mathsf R^n f,
 \qquad \|\mathsf R^n f\|\le2^{-n}\|f\|.
\]
The finite sums belong to that closed subspace, and the remainder tends to zero. Hence $f$ belongs to the same subspace. Returning to $v_*+W$ gives \eqref{eq:AC-main}, with density in $L^1(K,\lambda)$ by the support property.

For holomorphy, consider the isometric embedding
\[
 J:L^1(K,\lambda)\longrightarrow\mathscr M(K),
 \qquad J(f)=f\lambda.
\]
Since $\|J(f)\|_{\mathrm{TV}}=\|f\|_1$, its image is closed. By Theorem~\ref{thm:measure} and absolute continuity, the holomorphic map $k\mapsto\mu_x^k$ takes values in $J(L^1)$. Applying $J^{-1}$ gives $L^1$-holomorphy of $\rho_x^k$. Moreover,
\[
 \|\rho_x^k\|_1=\|\mu_x^k\|_{\mathrm{TV}},
\]
and the asserted uniform estimate follows from \eqref{eq:mu-TV-main}.

If $\mathscr A=\R^d$, relative and ambient Lebesgue measures agree. Otherwise $\mathscr A$ is ambient Lebesgue-null while $\mu_x^k(\mathscr A)=1$, so ambient absolute continuity fails. For $x$ off the reflecting hyperplanes of $R_I$,
\[
 s_ax-x=-\frac{2\ip{a}{x}}{|a|^2}a,\qquad
 \operatorname{span}_{\R}\{s_ax-x:a\in R_I\}=\operatorname{span}_{\R}R_I.
\]
This span lies in the direction space of $\mathscr A$. More precisely, for the orthogonal decomposition $R_I=\bigsqcup_{j=1}^\ell R^{(j)}$ into irreducible systems, put
\[
 W_j=\operatorname{span}_{\R}R^{(j)},\qquad
 W_0=(\operatorname{span}_{\R}R_I)^\perp.
\]
Write $x=x_0+x_1+\cdots+x_\ell$ in these subspaces. Then
\begin{equation}\label{eq:affine-components}
 \mathscr A_{x,I}=x_0+\bigoplus_{j:x_j\ne0}W_j.
\end{equation}
Indeed $G_I$ is the product of the reflection groups of the $R^{(j)}$. By irreducibility, each nonzero component $x_j$ has an orbit spanning $W_j$, with barycenter zero (the group on $W_j$ has no nonzero fixed vector). Its affine hull is $W_j$; a zero component has affine hull $\{0\}$. Products of the orbits give \eqref{eq:affine-components}, also for $R_I=\varnothing$ or $K$ a singleton. Consequently, ambient absolute continuity is equivalent to
\[
 W_0=\{0\},\qquad x_j\ne0\quad(1\le j\le\ell).
\]
This recovers \cite[Corollary~1.3]{JiangJingLiuWang} for real multiplicities.

\smallskip\noindent\emph{Equivalence for real multiplicities.}
Fix real $k^0\in\K_I$, strictly positive on $R_I$. Let $(J_t)_{t\ge0}$ be the continuous-time Markov chain on $G_I$ starting at $e$, with generator $\mathsf Q_{k^0}$ restricted to $G_I$. The transition $g\mapsto s_ag$ has rate $k^0(a)$ for $a\in R_+\cap R_I$. Its jump chain is irreducible, with constant total jump rate
\[
 q=\sum_{a\in R_+\cap R_I}k^0(a)>0.
\]

For $\xi\in\R^d$, the identity component of \eqref{eq:Trotter} applied to $\mathbf1$ on $G_I$ equals
\[
 \mathbb E_e\exp\left(i\sum_{j=0}^{N-1}
 (e^{-t_j}-e^{-t_{j+1}})\ip{J_{t_{j+1}}x}{\xi}\right).
\]
The stochastic factors give the transitions of $J_t$, and the diagonal factors give the exponential weights at the right endpoints. Letting the mesh tend to zero, dominated convergence yields
\[
 (U_t^x(k^0,\xi)\mathbf1)_e
 =\mathbb E_e\exp\left(i\int_0^t e^{-s}\ip{J_sx}{\xi}\,\dd s\right).
\]
By \eqref{eq:pointwise-limit} and Fourier uniqueness, letting $t\to\infty$ yields
\begin{equation}\label{eq:occupation-law}
 \mu_x^{k^0}=\operatorname{Law}_e(Y),\qquad
 Y=\int_0^\infty e^{-s}J_sx\,\dd s.
\end{equation}
The process $X_s=J_sx$ is Markov: the rate from $v$ to any distinct orbit point $v'$ is $\sum_{a:s_av=v'}k^0(a)$, over $a\in R_+\cap R_I$, and depends only on $v,v'$. Thus its generator is the one in Theorem~\ref{thm:absolute-continuity}, including at points on reflecting hyperplanes.

For reverse absolute continuity, use a finite-time version of the orbit-visiting simplex construction (cf. \cite[Proposition~3.1]{JiangJingLiuWang}). Choose an admissible sequence $g_0=e,g_1,\ldots,g_n$ visiting every element of $G_I$. Let $\mathscr B_t$ be the event of exactly $n$ jumps before $t$ following this sequence; its probability is positive. Since the jump rate is constant, the jump times are independent of the embedded chain. Conditional on $\mathscr B_t$, their joint density is $n!/t^n$ on
\[
 0<T_1<\cdots<T_n<t.
\]

Set $T_0=0$, $T_{n+1}=t$, and
\[
 p_j=e^{-T_j}-e^{-T_{j+1}}\quad(0\le j\le n),
 \qquad \sum_{j=0}^n p_j=1-e^{-t}.
\]
The change of variables from $(T_1,\ldots,T_n)$ to $(p_0,\ldots,p_{n-1})$ is a smooth bijection with nonvanishing Jacobian onto
\[
 \Delta_t=\left\{(p_0,\ldots,p_{n-1})\in(0,\infty)^n:
 \sum_{j=0}^{n-1}p_j<1-e^{-t}\right\},
\]
Its inverse is $T_j=-\log(1-\sum_{\ell=0}^{j-1}p_\ell)$. Hence the conditional coefficient law has strictly positive density on $\Delta_t$. Write
\[
 Y=\sum_{j=0}^n p_jg_jx+e^{-t}Z_t,\qquad
 Z_t=\int_0^\infty e^{-s}J_{t+s}x\,\dd s\in K.
\]
On $\mathscr B_t$, $J_t=g_n$ is fixed. The Markov property therefore makes $Z_t$ and the coefficient vector conditionally independent.

For each $z\in K$, the affine map
\[
 \Psi_{t,z}(p)=\sum_{j=0}^{n-1}p_jg_jx
 +\left(1-e^{-t}-\sum_{j=0}^{n-1}p_j\right)g_nx+e^{-t}z
\]
has rank $\dim\mathscr A$ because the differences $g_jx-g_nx$ span its direction space. Moreover,
\[
 \Psi_{t,z}(\Delta_t)=(1-e^{-t})\operatorname{ri}(K)+e^{-t}z.
\]
Indeed, positive barycentric coefficients of all orbit points give exactly the relative interior: conversely, subtracting a sufficiently small positive multiple of their barycenter and rescaling a relative interior point gives nonnegative barycentric coefficients, which become strictly positive after restoring the barycenter.

Split the coefficient space into the kernel of the linear part of $\Psi_{t,z}$ and a complement. Fubini's theorem shows that the image of the positive-density measure on $\Delta_t$ is equivalent to relative Lebesgue measure on $\Psi_{t,z}(\Delta_t)$, since each fiber there meets the open simplex in a nonempty relatively open set.

Let $B\subseteq K$ be Borel with $\lambda(B)>0$. The relative boundary is null, so choose a compact $B_0\subset B\cap\operatorname{ri}(K)$ of positive measure. For sufficiently large $t$, uniformly in $z\in K$,
\[
 B_0\subseteq (1-e^{-t})\operatorname{ri}(K)+e^{-t}z.
\]
Indeed $(y-e^{-t}z)/(1-e^{-t})\to y$ uniformly on $B_0\times K$, and $B_0$ has positive relative distance from the boundary. The conditional law given $\mathscr B_t$ and $Z_t=z$ therefore assigns positive mass to $B_0$ for each $z\in K$. Integrating over $Z_t$ gives
\[
 \mu_x^{k^0}(B)\ge\mathbb P_e(\mathscr B_t)\,
 \mathbb P_e(Y\in B_0\mid\mathscr B_t)>0.
\]
Thus $\lambda\ll\mu_x^{k^0}$. Combining this with absolute continuity gives
\[
 \mu_x^{k^0}\sim\lambda,\qquad \rho_x^{k^0}(y)>0
 \quad\text{for $\lambda$-almost every }y.
\]
Thus \eqref{eq:real-equivalence} is proved without invoking any equivalence theorem.

\smallskip\noindent\emph{Equivalence for almost every complex multiplicity.}
Fix this $k^0$ and renumber the coordinates in $I$ as $1,\ldots,m$. The biholomorphism $\Phi:\mathbb D^m\to\K_I$ is given by
\[
 \Phi_j(w)=k^0_j\frac{1+w_j}{1-w_j},\qquad 1\le j\le m.
\]
Since $\Phi(0)=k^0$ and $\rho_x^k$ is $L^1$-holomorphic,
\[
 \rho_x^{\Phi(w)}=\sum_{\nu\in\N_0^m}a_\nu w^\nu
\]
in $L^1$, with local normal convergence. For $0<r<s<1$, put
\[
 C_s=\sup_{|w_j|\le s}\|\rho_x^{\Phi(w)}\|_1.
\]
By Cauchy's inequalities, $\|a_\nu\|_1\le C_s s^{-|\nu|}$. Summing these bounds and applying Tonelli's theorem gives
\[
 \int_{K}\sum_\nu|a_\nu(y)|r^{|\nu|}\,\dd\lambda(y)
 =\sum_\nu\|a_\nu\|_1r^{|\nu|}
 \le C_s(1-r/s)^{-m}<\infty.
\]
Taking a countable sequence of radii tending to one gives a single $\lambda$-null set outside which
\[
 \widetilde\rho(w,y)=\sum_{\nu\in\N_0^m}a_\nu(y)w^\nu
\]
converges locally uniformly in $w$. Set $\widetilde\rho=0$ on this null set. The series is jointly measurable and represents $\rho_x^{\Phi(w)}$ in $L^1$ by the preceding integrable majorant. For almost every $y$, it is holomorphic in $w$.

By real-parameter equivalence,
\[
 \widetilde\rho(0,y)=\rho_x^{k^0}(y)>0\qquad\text{for $\lambda$-almost every }y.
\]
For such $y$, $\widetilde\rho(\cdot,y)$ is not identically zero, so its zero set in $\mathbb D^m$ is Lebesgue-null. Writing $m_{2m}$ for Lebesgue measure on $\C^m$, Fubini gives
\[
 \begin{aligned}
 \int_{\mathbb D^m}\lambda(\{y:\widetilde\rho(w,y)=0\})\,\dd m_{2m}(w)
 &=\int_{K}m_{2m}(\{w:\widetilde\rho(w,y)=0\})\,\dd\lambda(y)\\
 &=0.
 \end{aligned}
\]
Hence $\widetilde\rho(w,y)\ne0$ for $\lambda$-almost every $y$, for almost every $w$. Since $\Phi$ locally preserves Lebesgue-null sets,
\[
 \lambda(\{y\in K:\rho_x^k(y)=0\})=0
 \quad\text{for Lebesgue-almost every }k\in\K_I.
\]
For these multiplicities, the identity
\[
 \dd|\mu_x^k|=|\rho_x^k|\,\dd\lambda
\]
implies $|\mu_x^k|\sim\lambda$, proving \eqref{eq:ae-equivalence}. Since $\supp\lambda=K$, both equivalence assertions give exact support. The argument is carried out in $\K_I$ itself, not by restricting an exceptional set from the full parameter space.
\end{proof}

\begin{remark}\label{rem:changing-support}
Fixed multiplicity support is essential for holomorphy. Take $x$ with $\dim\mathscr A_x>0$ and let a strictly positive real multiplicity tend to zero. Since $\mu_x^k$ has no atom at $x$ while $\mu_x^0=\delta_x$, one has
\[
 \|\mu_x^k-\mu_x^0\|_{\mathrm{TV}}=2.
\]
Thus total variation continuity need not hold when the set of roots of nonzero multiplicity changes.
\end{remark}

\begin{proof}[Proof of Theorem~\ref{thm:meromorphic}]
Fix $x\in\R^d$ and $k_0\in\K$. For regular $k_0$, take $p_0=1$ by Theorem~\ref{thm:distribution}. At a singular $k_0$, the scalar continuation and its polar-divisor description \cite[Proposition~6.7 and Theorem~9.7]{Opdam93} give a local polynomial denominator $p_0$, a product of the relevant affine linear factors to sufficiently high powers, such that
\[
 \widetilde E_k(x,z)=p_0(k)E_k(x,z)
\]
extends jointly holomorphically near $k_0$ in the parameter and space variables. We show that this preserves the exponential type associated with $K_x$.

By local finiteness, choose a neighborhood meeting only the singular hyperplanes through $k_0$ and a direction $v$ transverse to them. For small $\varepsilon>0$, the circle $k_0+\varepsilon e^{i\theta}v$ lies in the regular set. Shrink the neighborhood so that all translated circles $k+\varepsilon e^{i\theta}v$ lie in a fixed compact subset of $\K^{\mathrm{reg}}$ and their discs remain in the holomorphy domain of $\widetilde E$. Cauchy's formula then gives
\[
 \widetilde E_k(x,z)=\frac1{2\pi}\int_0^{2\pi}
 p_0(k+\varepsilon e^{i\theta}v)E_{k+\varepsilon e^{i\theta}v}(x,z)\,\dd\theta.
\]
Applying Lemma~\ref{lem:pw} uniformly on these circles, where $p_0$ is bounded, yields
\begin{equation}\label{eq:regpw}
 |\widetilde E_k(x,z)|\le C(1+|z|)^N e^{h_x(\Ree z)},
\end{equation}
uniformly near $k_0$, including at singular parameters. Therefore the Paley--Wiener--Schwartz theorem gives a unique distribution $w_x^k$ satisfying
\[
 \supp w_x^k\subseteq K_x,\qquad \FL w_x^k(z)=\widetilde E_k(x,z).
\]
For a compactly supported smooth test function $\varphi$, Fourier inversion gives
\[
 \ip{w_x^k}{\varphi}=(2\pi)^{-d}\int_{\R^d}
 \widetilde E_k(x,i\xi)\widehat\varphi(\xi)\,\dd\xi.
\]
With \eqref{eq:regpw}, the Morera and Cauchy estimates in the proof of Theorem~\ref{thm:distribution} apply to $\widetilde E_k$. Hence $k\mapsto w_x^k$ is strongly holomorphic.

For regular $k$,
\[
 \FL w_x^k(z)=p_0(k)E_k(x,z)=\FL(p_0(k)u_x^k)(z).
\]
Injectivity of the Fourier--Laplace transform therefore gives
\[
 w_x^k=p_0(k)u_x^k.
\]
Thus $w_x^k$ gives the required extension. For two local constructions $(p_1,w_1)$ and $(p_2,w_2)$, on the regular part of their overlap,
\[
 p_2w_1=p_2p_1u_x^k=p_1w_2.
\]
Continuity and density of the regular locus extend the equality to the overlap. Hence the quotients $w_1/p_1$ and $w_2/p_2$ agree, giving the meromorphic family.
\end{proof}

\begin{proof}[Proof of Theorem~\ref{thm:sharpness}]
We use the radial asymptotic system of \cite{RoeslerDeJeuAsymptotic}. Fix regular $k$ and $\xi\in\R^d$, and assume $x$ separates the distinct points of $G\xi$ (excluding finitely many proper hyperplanes). Write $O=G\xi$, $d_v=\ip{v}{x}$, and $\kappa_\xi=\kappa_\xi(k)$. If $O$ is a singleton, then $\kappa_\xi=0$ and the condition holds. Otherwise put
\[
 D=\diag(d_v)_{v\in O},\qquad
 F(t)=(E_k(v,itx))_{v\in O},\qquad
 (Q^\xi F)_v=\sum_{a\in R_+} k(a)(F_{s_av}-F_v).
\]
The diagonal entries of $Q^\xi$ are $-\kappa_\xi$: terms with $s_av=v$ vanish, and the remaining sum is constant on $O$ by $G$-invariance. Thus $A=Q^\xi+\kappa_\xi I$ has zero diagonal. Homogeneity and \eqref{eq:radialODE} on the distinct orbit points yield
\[
 F'(t)=\left(iD-\frac{\kappa_\xi}{t}I+\frac{A}{t}\right)F(t).
\]
For $t>0$, set $t^{\kappa_\xi}=\exp(\kappa_\xi\log t)$ and $Z(t)=t^{\kappa_\xi}e^{-itD}F(t)$. Then
\[
 Z'(t)=C(t)Z(t),\qquad
 C(t)=t^{-1}e^{-itD}Ae^{itD}.
\]
Each off-diagonal entry of $C(t)$ is a constant multiple of $t^{-1}e^{it(d_w-d_v)}$, with $d_w-d_v\ne0$, and the diagonal is zero. Integration by parts gives
\[
 H(t):=\int_t^\infty C(s)\,\dd s=O(t^{-1}),\qquad H'(t)=-C(t).
\]
For sufficiently large $t$, the matrix $I-H(t)$ is invertible. Make the substitution $Z(t)=(I-H(t))Y(t)$. Differentiation gives
\[
 Y'(t)=-(I-H(t))^{-1}C(t)H(t)Y(t)=B(t)Y(t),
 \qquad \|B(t)\|_{\op}=O(t^{-2}).
\]
Gronwall's inequality gives boundedness of $Y$ for large $t$. Since $B$ is integrable, the integral equation yields $Y(t)=c+O(t^{-1})$. Moreover $F\ne0$ as a solution, since it tends to $\mathbf1$ at zero. Thus $Y(t_0)\ne0$ for sufficiently large $t_0$, and the differential inequality for its norm gives
\[
 \|Y(t)\|\ge\|Y(t_0)\|
        \exp\left(-\int_{t_0}^{t}\|B(s)\|_{\op}\,\dd s\right)
\]
Taking $t\to\infty$ gives $\|c\|>0$. Consequently,
\begin{equation}\label{eq:ray-asymptotic}
 E_k(v,itx)=t^{-\kappa_\xi}e^{itd_v}
                     \big(c_v+O(t^{-1})\big),\qquad t\to\infty,
\end{equation}
where at least one $c_v$ is nonzero.

Suppose that $u_x^k$ is a finite measure. By symmetry and homogeneity of the kernel,
\[
 E_k(v,itx)=E_k(x,itv)
          =\int_{K_x}e^{it\ip{v}{y}}\,\dd u_x^k(y),
 \qquad v\in O.
\]
Choose $v\in O$ with $c_v\ne0$. If $\Ree\kappa_\xi<0$, \eqref{eq:ray-asymptotic} contradicts the boundedness of this Fourier transform on the real axis.

Suppose now that $\kappa_\xi=i\beta$, $\beta\in\R\setminus\{0\}$. Let $\nu$ be the pushforward of $u_x^k$ by $y\mapsto\ip{v}{y}$. Then
\[
 \frac1T\int_0^T e^{-itd_v}E_k(v,itx)\,\dd t
 =\int_{\R}\left(\frac1T\int_0^T e^{it(s-d_v)}\,\dd t\right)
                \dd\nu(s)
 \longrightarrow \nu(\{d_v\}),
\]
by dominated convergence; the expression in parentheses is bounded in modulus by one and tends to zero unless $s=d_v$. On the other hand, \eqref{eq:ray-asymptotic} implies that the same average equals
\[
 \frac{c_v}{1-i\beta}\,T^{-i\beta}+o(1).
\]
Indeed the averaged error over $[1,T]$ is $O(\log T/T)$, and the remaining fixed interval contributes $O(T^{-1})$. Since $c_v\ne0$ and $\beta\ne0$, the right-hand side does not converge, proving \eqref{eq:wall-obstruction}.

Now suppose $x$ lies off the reflecting hyperplanes. Its orbit points $gx$ are distinct. We may choose $\xi$ off the reflecting hyperplanes and outside the finitely many hyperplanes $\ip{gx-hx}{\xi}=0$ for $g\ne h$. Then $x$ separates $G\xi$ and $\kappa_\xi=\kappa(k)$. The first necessary condition follows.

If there is just one reflection class, then $\kappa(k)=|R_+|k$, with $|R_+|>0$. The necessary condition reduces to $\Ree k>0$ or $k=0$. Conversely, Theorem~\ref{thm:measure} gives a measure for precisely these values, proving sharpness in that case.
\end{proof}

\begin{remark}\label{rem:wall-example}
For the root system $B_2$, let $k_1$ be the multiplicity on the short roots $\pm e_1,\pm e_2$ and $k_2$ that on the long roots $\pm e_1\pm e_2$. With $\xi=e_1$ and $\xi=e_1+e_2$, respectively, \eqref{eq:wall-obstruction} gives
\[
 \begin{aligned}
 &\Ree(k_1+2k_2)>0\quad\text{or}\quad k_1+2k_2=0,\\
 &\Ree(2k_1+k_2)>0\quad\text{or}\quad 2k_1+k_2=0.
 \end{aligned}
\]
Both conditions hold whenever $u_x^k$ is a finite measure and $x$ belongs to the open dense set separating both orbits. These conditions complement, but do not replace, the condition from a direction off the reflecting hyperplanes.
\end{remark}

\begin{remark}\label{rem:rank-one}
In rank one, the obstruction can also be seen from moments without a ray asymptotic. For $x=1$ and regular $k$, the classical formula \cite[p.~104]{RoeslerNotes} is
\[
 V_k[y^{2n}](1)=\frac{(1/2)_n}{(k+1/2)_n}
       \sim\frac{\Gamma(k+1/2)}{\Gamma(1/2)}n^{-k}.
\]
For a finite measure on $[-1,1]$ these moments must converge, by dominated convergence, to the mass of $\{-1,1\}$. Their moduli diverge when $\Ree k<0$. For $k=i\beta\ne0$, their moduli tend to a nonzero constant, but the ratio of the moments of indices $\lfloor cn\rfloor$ and $n$ tends to $c^{-i\beta}\ne1$ for an appropriate $c>1$. Thus convergence is again impossible. This illustrates explicitly why the hypothesis $\Ree k\ge0$ alone cannot replace membership in $\K_*$.
\end{remark}

\end{document}